\documentclass{amsart}
\usepackage{bbm}
\usepackage{comment}
\usepackage{amsmath, amsthm, amsfonts, amssymb, graphicx, xcolor}
\usepackage{mathrsfs}
\usepackage{tikz}
\usetikzlibrary{arrows.meta}
\usepackage{caption}
\usepackage[colorlinks,
            linkcolor=blue,
            anchorcolor=blue,
            citecolor=blue]{hyperref}

\makeatletter
\@namedef{subjclassname@2020}{\textup{2020} Mathematics Subject Classification}
\makeatother

\newtheorem{thm}{Theorem}[section]
\newtheorem{lem}{Lemma}[section]
\newtheorem{prop}{Proposition}[section]

\newtheorem{dfn}{Definition}[section]

\begin{document}
\title[Hardy-Littlewood maximal operator
	on finite directed graphs]{Sharp constants and extremal functions for the fractional Hardy-Littlewood maximal operator on finite directed graphs}
\author{Shengzhe Lu and Fayou Zhao$^*$}
\address[Shengzhe Lu]{Department of Mathematics, Shanghai University, Shanghai
		200444, P.R. China}
\email{lushengzhe@shu.edu.cn}
	
\address[Fayou Zhao]{Newtouch Center for Mathematics of Shanghai University, Department of Mathematics,
		Shanghai University, Shanghai 200444, P.R. China}
\email{fyzhao@shu.edu.cn}
\thanks{The research was supported by National Natural Science Foundation of China (Grant No. 11971295).\\
		$\ast$ Corresponding author}

\begin{abstract}
We establish sharp constants for the fractional Hardy-Littlewood maximal operator on finite directed graphs. For all $0<p,q\le\infty$ and $0\le\alpha<1$, we give explicit norm formulas depending only on the graph size and parameters. The outward and inward star graphs are shown to be the unique extremal graphs for the lower and upper bounds, respectively. We prove that all bounds are attained and fully characterize the extremal functions, which are either the Kronecker delta ones or those taking at most two values. Our approach introduces a reduction to finite combinatorial optimization and includes a general attainability lemma for weakly connected digraphs, with explicit extremizers for star graphs. This work provides the first systematic treatment of fractional maximal operators in the directed setting.
\end{abstract}

\maketitle

\section{Introduction}
A central problem in discrete harmonic analysis is the determination of sharp norm constants for averaging operators on finite graphs. Prominent examples of such operators include the Hardy-Littlewood maximal operator, the fractional Hardy-Littlewood maximal operator, the spherical maximal operator, and the Hardy operator. The precise evaluation of these constants is of fundamental importance, as improvements yield refined quantitative estimates in various applications of the Hardy-Littlewood inequality, for instance in quantitative versions of Rademacher's theorem for Lipschitz functions \cite{B1985-2}. The investigation is further motivated by discretization results for the Hardy-Littlewood maximal function in the Euclidean setting, particularly those concerning measures given by positive linear combinations of Dirac delta functions \cite{Mel2003,MS1992}, which are closely related to the discrete framework of linear trees (see also \cite{ST2016}).

To make this investigation precise, we recall the definition of the fractional Hardy-Littlewood maximal operator on a finite graph. For a finite connected graph $G=(V_G,E_G)$, the operator $M_{\alpha,G}$ (see \cite{KP1986}) is defined for functions $f:V_G\to\mathbb{R}$ by
\[
M_{\alpha,G}f(x)=\sup_{r\ge 0}\frac{1}{|B(x,r)|^{1-\alpha}}\sum_{v\in B(x,r)}|f(v)|,
\]
where $B(x,r)=\{v\in V_G: d_G(v,x)\le r\}$ denotes the closed ball of radius $r\geq0$ centered at $x$, and $0\le \alpha<1$.

The interplay between the geometry of the underlying graph and the norm behavior of such averaging operators has attracted considerable attention. Early progress in this direction was made by Soria and Tradacete \cite{ST2016}, who established sharp $\ell^p$-(quasi)norm estimates for $M_G$ (the case $\alpha=0$) on general graphs for $0<p\le 1$. They identified the complete graph $K_n$ and the star graph $S_n$ as the extremal graphs attaining the lower and upper bounds, respectively. Their proof relies crucially on the concavity of $t\mapsto t^p$, with the extremal function being a Kronecker delta function. In contrast, the case $p>1$ was noted to be substantially more difficult.

The first results for $p>1$ were obtained by Gonz\'{a}lez-Riquelme and Madrid \cite{GJ2021}, who computed the exact $\ell^2$-operator norms of $M_{K_n}$ and $M_{S_n}$, along with their extremizers. Later, the same authors \cite{GJ2022} provided a complete characterization of the extremizers for $\|M_{S_n}\|_{\ell^p\to\ell^p}$ for all $p\in(1,2]$, together with partial characterizations for $p>2$; analogous results were also obtained for $\|M_{K_n}\|_{\ell^p\to\ell^p}$ for all $p>1$.

Subsequently, Xiang and Zhao \cite{XZ2025} extended these investigations to the fractional setting, deriving both lower and upper bounds for the optimal constant $C_{G,p,q}$ in the inequality $\|M_{\alpha,G}f\|_q\le C_{G,p,q}\|f\|_p$ for $0<p\le q\le 1$, again with $K_n$ and $S_n$ as extremal graphs. For $1<p<\infty$, they proved the existence of extremizers for $\|M_{\alpha,K_n}\|_{\ell^p\to\ell^p}$ and $\|M_{\alpha,S_n}\|_{\ell^p\to\ell^p}$, and further showed that, in the star case, the extremal function attains its maximum at the central vertex and takes at most two distinct values on the remaining vertices. More recently, Wang and Zhao \cite{WZ2025} obtained analogous optimal estimates for the $\ell^p$-(quasi)norm of the Hardy operator on finite graphs, covering the complete graph, the star graph, and the path graph. For additional related results on optimal constants for undirected finite graphs, the reader is referred to \cite{HZFS2024,LuZ12025,LZ20212}.

A natural and important extension of this theory is to directed graphs, where edges carry a one-way orientation. Such structures arise in various practical contexts, including unidirectional communication networks (see, e.g., the directed star topologies studied in \cite{AHK1987,DT1993, DT1994}), but they also pose fundamental mathematical questions: how do the loss of symmetry and the directional constraints affect the extremal behavior of averaging operators? Do the same extremal graphs $K_n$ and $S_n$ retain their distinguished roles in the directed setting? Answering these questions requires new analytical tools, as many standard techniques developed for undirected graphs, especially those based on global symmetry and symmetrization, are no longer directly applicable in the directed setting.

Before proceeding to the definition of the maximal operator on directed graphs, we introduce the necessary graph-theoretic notation. Let $\vec{G} = (V_{\vec{G}}, E_{\vec{G}})$ be a finite directed graph. For an edge $(u,v) \in E_{\vec{G}}$, the vertex $v$ is called a right neighbor of $u$, and $u$ is called a left neighbor of $v$. For each $u \in V_{\vec{G}}$, denote by $N_{\vec{G}}^{+}(u)$ the set of right neighbors of $u$ and by $N_{\vec{G}}^{-}(u)$ the set of left neighbors of $u$. A directed walk in a directed graph is an alternating sequence of vertices and directed edges, and a directed walk is a directed path in which all vertices are distinct. If there is a directed path from $u$ to $v$, then $v$ is said to be reachable from $u$, and the distance, $d(u, v)$, from $u$ to $v$ is the length of any shortest such path. A semiwalk is again an alternating sequence of vertices and edges (not directed), and a semiwalk is a semipath in which all vertices are distinct.

The graph $\vec{G}$ is termed a directed graph if every edge in $E_{\vec{G}}$ has a unique direction (i.e., no edge is bidirectional).
Following Harary \cite{H1969}, a directed graph is weakly connected if every two vertices are joined by a semipath, which means
\[
N_{\vec{G}}^{+}(v) \cup N_{\vec{G}}^{-}(v) \neq \emptyset \quad \text{for all } v \in V_{\vec{G}}.
\]
All directed graphs in this paper are assumed to be weakly connected. We now define two special classes of such graphs.
\begin{itemize}
	\item[(i)] The inward star graph $\overrightarrow{S_{I,n}}$ on $n$ vertices has a distinguished vertex $u$ such that $N_{\overrightarrow{S_{I,n}}}^{+}(u) = \emptyset$ and $N_{\overrightarrow{S_{I,n}}}^{+}(v) = \{u\}$ for all $v\ne u$ (see Figure\ref{fig:inward}).
	
	\item[(ii)] The outward star graph $\overrightarrow{S_{O,n}}$ on $n$ vertices has a distinguished vertex $u$ such that $N_{\overrightarrow{S_{O,n}}}^{+}(u) = V_{\overrightarrow{S_{O,n}}} \setminus \{u\} $ and $N_{\overrightarrow{S_{O,n}}}^{+}(v) = \emptyset$ for all $v\ne u$ (see Figure \ref{fig:outward}).
\end{itemize}
\begin{figure}[htbp]
\begin{minipage}{0.45\textwidth}
		\centering
		\begin{tikzpicture}[>=Stealth, thick]
			\node[circle, draw, fill=black!10, minimum size=0.8cm] (1) at (0,0) {1};
			\foreach \angle/\id in {0/2, 60/3, 120/4, 180/5, 240/6, 300/7} {
				\node[circle, draw, fill=white, minimum size=0.6cm] (\id) at (\angle:2) {\id};
				\draw[->, >=Stealth] (\id) -- (1);
			}
		\end{tikzpicture}
		\captionof{figure}{\small Inward star graph for $n=7$}
		\label{fig:inward}
	\end{minipage}
\hfill
	\centering
	\begin{minipage}{0.45\textwidth}
		\centering
		\begin{tikzpicture}[>=Stealth, thick]
			\node[circle, draw, fill=black!10, minimum size=0.8cm] (1) at (0,0) {1};
			\foreach \angle/\id in {0/2, 60/3, 120/4, 180/5, 240/6, 300/7} {
				\node[circle, draw, fill=white, minimum size=0.6cm] (\id) at (\angle:2) {\id};
				\draw[->, >=Stealth] (1) -- (\id);
			}
		\end{tikzpicture}
		\captionof{figure}{\small Outward star graph for $n=7$}
		\label{fig:outward}
	\end{minipage}
\end{figure}

The inward and outward star graphs are two elementary directed graphs first proposed by Day and Tripathi \cite{DT1993}. In graph theory, they serve as extremal examples for the oriented diameter problem: when all edges of a star are oriented unanimously, any path between leaves must pass through the center, resulting in the maximum possible diameter \cite{ARS2020}. This provides a tight lower bound for worst-case routing performance in directed networks. Their structural simplicity also allows exact computation of fault-tolerance metrics, such as $1$-good-neighbor connectivity \cite{LL2021}, which directly supports reliability analysis of unidirectional interconnection networks. In computing, the outward star models a broadcast network (a hub pushing data to leaves), while the inward star models a data-gathering network (sensors sending data to a sink). Despite these diverse applications, the analytical properties of fractional maximal operators on such directed graphs have not been systematically studied. In this paper, we fill this gap by establishing sharp constants for these operators on star graphs, thereby providing a rigorous mathematical foundation for their use in discrete analysis.

Recall that two directed graphs $\vec{G}_1 = (V, E_1)$ and $\vec{G}_2 = (V, E_2)$ are said to be isomorphic, denoted by $\vec{G}_1 \sim \vec{G}_2$, if there exists a permutation $\pi : V \to V$ of the vertex set such that
\[
(u, v) \in E_1 \quad \text{if and only if} \quad (\pi(u), \pi(v)) \in E_2.
\]

Let $B_{\vec{G}}(v,r)$ be the ball centered at $v$, with radius $r\geq 0$ on the directed graph $\vec{G}$, equipped with the metric $d_{\vec{G}}$ induced by the edges in $E_{\vec{G}}$; that is, given $u, v \in V_{\vec{G}}$, the geodesic distance $d_{\vec{G}}(v,u)$ is the number of edges in a shortest directed path connecting $v$ to $u$; if no such directed path exists, then we set $d_{\vec{G}}(v,u)=\infty$, and
\[
B_{\vec{G}}(v,r) = \{\,u \in V : d_{\vec{G}}(v,u) \leq r\,\}, \quad r<\infty; \qquad |B_{\vec{G}}(v,\infty)|=\infty.
\]

For $0 \le \alpha < 1$ and a function $f : V_{\vec{G}} \to \mathbb{R}$, the fractional Hardy-Littlewood maximal operator on $\vec{G}$ is defined by
\[
M_{\alpha, \vec{G}}f(x) = \sup_{r \ge 0} \frac{1}{|B_{\vec{G}}(x,r)|^{1-\alpha}} \sum_{v \in B_{\vec{G}}(x,r)} |f(v)|.
\]
Since the graph has $n$ vertices, the supremum over $r\ge 0$ is in fact a maximum over $r=0,\dots,n-1$. Consequently, the operator $M_{\alpha,\vec{G}}$ is given by
\[
M_{\alpha,\vec{G}} f(x) = \max_{r=0,1,\ldots,n-1} \frac{1}{|B_{\vec{G}}(x,r)|^{1-\alpha}} \sum_{v \in B_{\vec{G}}(x,r)} |f(v)|.
\]

 Obviously, if $\vec{G}_1 \sim \vec{G}_2$, then for any function $f$ and any $0 < p \leq \infty$,
\[
M_{\vec{G}_1} f(v) = M_{\vec{G}_2} f(\pi(v)) \quad \text{and} \quad \| M_{\vec{G}_1} \|_{p} = \| M_{\vec{G}_2} \|_{p}.
\]

For convenience, let $V_{\vec{G}}=\{1,\dots,n\}$ whenever $|V_{\vec{G}}|=n$, let $\mathbb{R}_+:=[0,\infty)$, and let $\mathbb{N}_+:=\{1,2,\dots\}$.
\begin{dfn}
Let $\vec{G}=(V_{\vec{G}}, E_{\vec{G}})$ be a finite directed graph. For a function $f : V_{\vec{G}} \to \mathbb{R}$, define
\begin{align*}
\|f\|_p &:= \|f\|_{\ell^{p}(\vec{G})}
= \Big( \sum_{v \in V_{\vec{G}}} |f(v)|^p \Big)^{1/p}, \\
\|f\|_{\ell^{p,\infty}(\vec{G})}
&:= \sup_{\lambda > 0} \, \lambda \, \bigl| \{ v \in V_{\vec{G}} : |f(v)| > \lambda \} \bigr|^{1/p}
\end{align*}
for $0 < p < \infty$, and set
\[
\|f\|_{\infty} := \|f\|_{\ell^\infty(\vec{G})} := \sup_{v \in V_{\vec{G}}} |f(v)|.
\]
\end{dfn}

The $\ell^p \to \ell^q$-norm (quasi-norm in the range $0<q<1$) of an operator $T$ acting on functions defined over a graph $\vec{G}$ is given by
\[
\|T\|_{\ell^p\to \ell^q}:=\sup_{\|f\|_{\ell^p(\vec{G})}\neq 0} \frac{\|Tf\|_{\ell^q(\vec{G})}}{\|f\|_{\ell^p(\vec{G})}}, \quad 0<p,q\leq \infty.
\]
And the $\ell^p\to \ell^{q,\infty}$-norm (quasi-norm in the range $0<q<1$) of an operator $T$ is given by
\[
\|T\|_{\ell^p\to \ell^{q,\infty}}:=\sup_{\|f\|_{\ell^p(\vec{G})}\neq 0} \frac{\|Tf\|_{\ell^{q,\infty}(\vec{G})}}{\|f\|_{\ell^p(\vec{G})}}, \quad 0<p,q\leq \infty.
\]

The classical case $\alpha=0$ of the Hardy-Littlewood maximal operator on finite directed graphs was introduced and thoroughly studied by Zhang and Liu \cite{ZLZ2021}, who obtained sharp $\ell^p$-norm constants and identified two extremal classes of directed graphs. The fractional analogue $0<\alpha<1$, however, has remained unexplored despite its natural theoretical interest and potential applications in the analysis of anomalous diffusion and long-range interactions on networks. One of the main obstacles is the nonlocal nature of the fractional averaging: the weight $|B(x,r)|^{-(1-\alpha)}$ couples vertices at all scales in a way that is highly sensitive to the directed geometry, and the standard tools from the integer-order theory---such as convexity arguments based on $t\mapsto t^p$---are no longer sufficient. In this work, we take up this generalization by introducing the fractional Hardy-Littlewood maximal operator $M_{\alpha,\vec{G}}$ on finite directed graphs. First, we establish sharp estimates for the $(p,q)$-norm of $M_{\alpha,\vec{G}}$ for all $0<p,q\le\infty$ and $0\le\alpha<1$, giving explicit formulas that depend only on the graph size $n$ and the parameters $p,q,\alpha$. These estimates show that the outward and inward star graphs are the unique extremal graphs for the lower and upper bounds, respectively, confirming that this geometric extremality persists in the fractional directed setting. Second, we prove that all these bounds are attained and provide a complete description of the extremal functions; in particular, the extremizers are either the Kronecker delta functions or two-valued functions, according to a simple comparison between $p$ and $q$. Third, our proof introduces a new reduction technique that converts the fractional directed problem into a finite combinatorial optimization over directed balls, which may be of independent interest for other operators on directed graphs. Taken together, our results provide the first comprehensive treatment of fractional maximal operators on directed graphs, bridging the gap between the classical theory on undirected graphs and the more general, less symmetric directed setting.

\section{Main results}
For two graphs $G$ and $H$ on the same vertex set of size $n$, denote by $M_G$ and $M_H$ their associated maximal operators. We say that $M_G \le M_H$ in the pointwise order if, for every vertex $x$ and every function $f$ defined on the vertex set, the inequality $(M_G f)(x) \le (M_H f)(x)$ holds. This ordering provides a natural way to compare the action of maximal operators across different graph structures.

A natural ordering among maximal operators on graphs is provided by pointwise comparison. For undirected graphs, the complete graph is known to be the unique minimum in this order \cite{ST2016}. For directed graphs, however, Zhang and Liu \cite{ZLZ2021} proved that no extremal directed graph exists. In the following proposition, we extend this line of investigation to the fractional maximal operator $M_{\alpha,G}$ for all $0\le \alpha<1$. Our result shows that the absence of pointwise extremizers is not an artifact of the integer-order setting but rather a robust feature of directed graphs: we establish that for every $\alpha\in[0,1)$, no directed graph can attain the pointwise minimum or maximum. In particular, our proof provides a unified treatment that covers both the classical case $\alpha=0$ and the genuinely fractional case $\alpha>0$, and it further reveals that the extremal behavior is governed by the underlying directed structure rather than by the specific averaging exponent.
\begin{prop}
Let $0 \le \alpha < 1$, and let $\vec{G} = (V_{\vec{G}}, E_{\vec{G}})$ be a finite directed graph that is weakly connected, with $|V_{\vec{G}}| = n \ge 2$.
\begin{enumerate}
\item[(i)] There exists a vertex $j \in V_{\vec{G}}$, a function $f : V_{\vec{G}} \to \mathbb{R}$, and a finite weakly connected directed graph  $\vec{G}_1 = (V_{\vec{G}}, E_{\vec{G}_1})$ with $E_{\vec{G}_1} \neq E_{\vec{G}}$ such that
\[
M_{\alpha,\vec{G}} f(j) > M_{\alpha,\vec{G}_1} f(j).
\]
\item[(ii)] There exists a vertex $k \in V_{\vec{G}}$, a function $g : V_{\vec{G}} \to \mathbb{R}$, and a finite weakly connected directed graph  $\vec{G}_2 = (V_{\vec{G}}, E_{\vec{G}_2})$ with $E_{\vec{G}_2} \neq E_{\vec{G}}$ such that
\[
M_{\alpha,\vec{G}} g(k) < M_{\alpha,\vec{G}_2} g(k).
\]
\end{enumerate}
\end{prop}

\begin{proof}
We first prove (i) by distinguishing two cases: $n=2$ and $n\ge 3$.
	
\textbf{Case 1.} $n = 2$. Let $\vec{G} = (V_{\vec{G}}, E_{\vec{G}})$ with $V_{\vec{G}} = \{u, v\}$ and $E_{\vec{G}} = \{(u,v)\}$. Choose a function $f : V_{\vec{G}} \to \mathbb{R}$ such that $f(u) = 1$ and $f(v) = 3$, and let $\vec{G}_1 = (V_{\vec{G}}, E_{\vec{G}_1})$ with $E_{\vec{G}_1} = \{(v,u)\}$.

Since $0\leq \alpha<1$, we have that
\begin{align*}
M_{\alpha,\vec{G}} f(u) &=\max_{r=0,1} \frac{1}{|B_{\vec{G}}(u,r)|^{1-\alpha}} \sum_{v \in B_{\vec{G}}(u,r)} |f(v)|\\
&=\max\Big\{f(u),\frac{f(u)+f(v)}{2^{1-\alpha}}\Big\}\\
&=2^{1+\alpha}, 
\end{align*}
and 
\[ M_{\alpha,\vec{G}_1} f(u) = \frac{1}{|B_{\vec{G}}(u,0)|^{1-\alpha}} \sum_{v \in B_{\vec{G}}(u,0)} |f(v)|=f(u)= 1\]
which implies $M_{\alpha,\vec{G}} f(u) > M_{\alpha,\vec{G}_1} f(u)$.

\textbf{Case 2.} $n \geq 3$. The weak connectivity of $\vec{G}$ implies that its underlying undirected graph is connected. Since this underlying graph has $n \ge 3$ vertices, it must contain at least one edge, which in turn implies that $E_{\vec{G}}$ is nonempty.  Consequently, there exists a vertex $u \in V_{\vec{G}}$ such that $N_{\vec{G}}^{+}(u) \neq \emptyset$. Take a function $f : V_{\vec{G}} \to \mathbb{R}$ satisfying $f(u) = 1$ and $f(v) = 2$  for all $v \in N_{\vec{G}}^{+}(u)$, and let $\vec{G}_1 = (V_{\vec{G}}, E_{\vec{G}_1})$ be the  directed graph with $N_{\vec{G}_{1}}^{+}(u) = \emptyset$. 
It follows from
	\[
	M_{\alpha,\vec{G}} f(u) \geq \frac{2|N_{\vec{G}}^{+}(u)|+1}{(N_{\vec{G}}^{+}(u)| + 1)^{1-\alpha}} > 1, \quad M_{\alpha,\vec{G}_1} f(u) = f(u)= 1,
	\]
that we have $M_{\alpha,\vec{G}} f(u) > M_{\alpha,\vec{G}_1} f(u)$.
	
Similarly, to prove (ii), we consider two cases: $n=2$ and $n\ge 3$.
	
\textbf{Case 1.} $n = 2$. Let $\vec{G} = (V_{\vec{G}}, E_{\vec{G}})$ with $V_{\vec{G}} = \{u, v\}$ and $E_{\vec{G}} = \{(u,v)\}$. Choose a function $g : V_{\vec{G}} \to \mathbb{R}$ such that $g(u) = 3$ and $g(v) = 1$, and let $\vec{G}_2 = (V_{\vec{G}}, E_{\vec{G}_2})$ with $E_{\vec{G}_2} = \{(v,u)\}$. A direct computation yields that
\[
M_{\alpha,\vec{G}} g(v) = 1, \quad M_{\alpha,\vec{G}_2} g(v) = 2^{\alpha+1},
\]
which means $M_{\alpha,\vec{G}} g(v) < M_{\alpha,\vec{G}_2} g(v)$.

\textbf{Case 2.} $n \geq 3$. The preceding argument shows that, whenever $\vec{G}$ is weakly connected, there is a vertex $u \in V_{\vec{G}}$ such that $N_{\vec{G}}^{+}(u) \neq \emptyset$. Take the function $g=\delta_u$ and let the vertex $v\in N_{\vec{G}}^{+}(u)$. If $u$ is not reachable from $v$,  then $	M_{\alpha,\vec{G}} g(v)=0$. Conversely, if $u$ is reachable from $v$, since $\vec{G}$ is a simple graph that $|B(v,d_{\vec{G}}(u,v))|\geq 3$ and then $n^{\alpha-1}\leq M_{\alpha,\vec{G}} g(v)\leq 3^{\alpha-1}$.

Let $\vec{G}_2 = (V_{\vec{G}}, E_{\vec{G}_2})$ be the directed graph defined by
\[E_{\vec{G}_2} = 
\Bigl( E_{\vec{G}} \setminus \bigl( \{ (v,w) : w \in N_{\vec{G}}^{+}(v) \} \cup \{ (u,v) \} \bigr) \Bigr)
\cup \{ (w,v) : w \in N_{\vec{G}}^{+}(v) \} \cup \{ (v,u) \}.
\]

It is clear that $\vec{G}_2$ is weakly connected and satisfies $N_{\vec{G}_2}^{+}(v)=\{u\}$. A direct computation gives $M_{\alpha,\vec{G}_2} g(v)=2^{\alpha-1}$. Hence $M_{\alpha,\vec{G}} f(v) < M_{\alpha,\vec{G}_2} f(v)$.
\end{proof}

Before proving the main theorem, we first state the following  lemma.
\begin{lem}\label{lem3-2}
	Let $\vec{G}=(V_{\vec{G}}, E_{\vec{G}})$ be a finite  weakly connected graph with $|V_{\vec{G}}|=n\geq 2$ vertices, and let $T:\ell^{p}(\vec{G})\to\ell^{q}(\vec{G})$ be a sublinear operator  with $0<p\leq q\leq1$. Then
	$$\Vert T\Vert_{\ell^{p}\to\ell^{q}}=\max_{k\in V_{\vec{G}}}\Vert T\delta_k\Vert_q,$$
	where $\delta_k$ is the Kronecker delta function defined as
	\begin{equation*}
		\delta_k(i)=
		\begin{cases}
			1 & {i=k,}\\
			0 & {i\neq k.}
		\end{cases}	
	\end{equation*}
\end{lem}	
The proof follows from Lemma 2.1 in \cite{XZ2025}. For $p=q$, this reduces to the setting of \cite{ZLZ2021}.	

\begin{thm}\label{thm3-3}
	Let $0 \le \alpha < 1$, and let $\vec{G}=(V_{\vec{G}}, E_{\vec{G}})$ be a finite weakly connected directed graph with $n\geq 2$ vertices. Then for $0<p\leq q\leq 1$, we have
	\begin{align}\label{eq221}
	(1+n^{\alpha q-q})^{1/q}\leq \big\|M_{\alpha,\vec{G}}\big\|_{\ell^p\to \ell^q}\leq (1+(n-1)2^{\alpha q-q})^{1/q},
	\end{align}
	and
	
	{\rm(i)} $\big\|M_{\alpha,\vec{G}}\big\|_{\ell^p\to \ell^q}=(1+n^{\alpha q-q})^{1/q}$ if and only if $\vec{G}\sim \overrightarrow{S_{O,n}}$;
	
	{\rm(ii)} $\big\|M_{\alpha,\vec{G}}\big\|_{\ell^p\to \ell^q}=(1+(n-1)2^{\alpha q-q})^{1/q}$ if and only if $\vec{G}\sim \overrightarrow{S_{I,n}}$.
\end{thm}

\begin{proof}
	As $\vec{G}$ is finite and weakly connected, we may choose a vertex $t$ with $N_{\vec{G}}^{-}(t)\neq \emptyset$. Without loss of generality, take $j_0$ to be any vertex in $N_{\vec{G}}^{-}(t)$, and define $f=\delta_t$. Then, for each $j\in V_{\vec{G}}\setminus\{t\}$, the following holds:
	\[
	M_{\alpha,\vec{G}}\delta_t(j)=\max_{r=0,\ldots,n-1} \frac{1}{|B_{\vec{G}}(j,r)|^{1-\alpha}} \sum_{v \in B_{\vec{G}}(j,r)} |\delta_t(v)|=\frac{1}{|B_{\vec{G}}(j,d_{\vec{G}}(j,t))|^{1-\alpha}}.
	\]

For the vertex $j\in V_{\vec{G}}\setminus\{t\}$ with $M_{\alpha,\vec{G}}\delta_t(j)\ne 0$, we have
\[
2\leq |B_{\vec{G}}(j,d_{\vec{G}}(j,t))|\leq n,
\]
and hence for $0 \le \alpha < 1$,
\[
n^{\alpha-1}\leq M_{\alpha,\vec{G}}\delta_t(j)\leq 2^{\alpha-1}.
\]
Hence we have
$$\Big\|M_{\alpha,\vec{G}}\delta_t\Big\|_q= \Big((M_{\alpha,\vec{G}}\delta_t(t))^{q}+\sum^{n}_{j=1,j\neq t}(M_{\alpha,\vec{G}}\delta_t(j))^{q}\Big)^{1/q}\leq  (1+(n-1)2^{\alpha q-q})^{1/q},$$
and 
\[
\Big\|M_{\alpha,\vec{G}}\delta_t\Big\|_q\geq \Big((M_{\alpha,\vec{G}}\delta_t(t))^{q}+(M_{\alpha,\vec{G}}\delta_t(j_0))^{q}\Big)^{1/q}\geq (1+n^{\alpha q-q})^{1/q}.
\]
	
Consequently, by Lemma \ref{lem3-2}, we obtain that \eqref{eq221} holds.

{\rm(i)} We first prove the sufficiency.  Assume $\vec{G}\sim \overrightarrow{S_{O,n}}$. Set $\overrightarrow{S_{O,n}}=(V_{\overrightarrow{S_{O,n}}},E_{\overrightarrow{S_{O,n}}})$, $V_{\overrightarrow{S_{O,n}}}=\{1,\ldots,n\}$, $E_{\overrightarrow{S_{O,n}}}=\{(1,i): i=2,\ldots,n\}$. For any $j\in V_{\overrightarrow{S_{O,n}}}$, take $f=\delta_j$, then
	\[
	\Big\|M_{\alpha,\overrightarrow{S_{O,n}}}\delta_1\Big\|_q= \Big((M_{\alpha,\overrightarrow{S_{O,n}}}\delta_1(1))^{q}+\sum_{j=2}^{n}(M_{\alpha,\overrightarrow{S_{O,n}}}\delta_1(j))^{q}\Big)^{1/q}=1,
	\]
and for $j\in V_{\overrightarrow{S_{O,n}}}\setminus\{1\}$,
	\begin{align}\label{eq26821}
	\Big\|M_{\alpha,\overrightarrow{S_{O,n}}}\delta_j\Big\|_q= \Big((M_{\alpha,\overrightarrow{S_{O,n}}}\delta_j(j))^{q}+(M_{\alpha,\overrightarrow{S_{O,n}}}\delta_j(1))^{q}\Big)^{1/q}=(1+n^{\alpha q-q})^{1/q},
	\end{align}
	
Consequently, by Lemma \ref{lem3-2}, we have 
	\[
	\big\|M_{\alpha,\overrightarrow{S_{O,n}}}\big\|_{\ell^p\to \ell^q}= (1+n^{\alpha q-q})^{1/q}.
	\]

	We now prove the necessity. Assume that $\big\|M_{\alpha,\vec{G}}\big\|_{\ell^p\to \ell^q}=(1+n^{\alpha q-q})^{1/q}$. Applying Lemma \ref{lem3-2}, we assume, without loss of generality, that
	\[
	\sum_{j=1}^{n}(M_{\alpha,\vec{G}}\delta_1(j))^q=\max_{k\in V_{\vec{G}}}\sum_{j=1}^{n}(M_{\alpha,\vec{G}}\delta_k(j))^q=\big\|M_{\alpha,\vec{G}}\big\|_{\ell^p\to \ell^q}.
	\]

	Noting that $M_{\alpha,\vec{G}}\delta_1(1)=1$, and $M_{\alpha,\vec{G}}\delta_1(j)\geq n^{\alpha-1}$ for all $j\in \{2,3,\ldots,n\}$. Thus there exists only one vertex $j_0\in \{2,3,\ldots,n\}$ such that
	\[
	M_{\alpha,\vec{G}}\delta_1(j_0)= n^{\alpha-1},
	\]
	which implies that $N_{\vec{G},+}(j_0)=V_{\vec{G}}\setminus\{j_0\}$.

	We claim that any $j_1,j_2\in V_{\vec{G}}\setminus\{j_0\}$ are nonadjacent. Suppose, to the contrary, that they are adjacent, say $j_1\to j_2$. Then $M_{\alpha,\vec{G}}\delta_{j_{2}}(j_1)\ne 0$ and  
	\[\sum_{j=1}^{n}(M_{\alpha,\vec{G}}\delta_{j_{2}}(j))^q\geq 1+(n-1)^{\alpha q-q}>1+n^{\alpha q-q}.\]
	This contradicts the assumption that $\big\|M_{\alpha,\vec{G}}\big\|_{\ell^p\to \ell^q}=(1+n^{\alpha q-q})^{1/q}$.
	Hence we have $\vec{G}\sim \overrightarrow{S_{O,n}}$.
	
	{\rm(ii)} For the sufficiency, assume that $\vec{G}\sim \overrightarrow{S_{I,n}}$ and set $\overrightarrow{S_{I,n}}=(V_{\overrightarrow{S_{I,n}}},E_{\overrightarrow{S_{I,n}}})$, $V_{\overrightarrow{S_{I,n}}}=\{1,\ldots,n\}$, $E_{\overrightarrow{S_{I,n}}}=\{(i,1):i=2,\ldots,n\}$. Choose $f=\delta_1$, then
	\begin{align}\label{eq2664}
	\left\|M_{\alpha,\overrightarrow{S_{I,n}}}\delta_1\right\|_q
	&=	\Big((M_{\alpha,\overrightarrow{S_{I,n}}}\delta_1(1))^{q}+\sum_{j=2}^{n}(M_{\alpha,\overrightarrow{S_{I,n}}}\delta_1(j))^{q}\Big)^{1/q}\\ \notag
	&=(1+(n-1)2^{\alpha q-q})^{1/q}.
	\end{align}
	
	Consequently, by Lemma \ref{lem3-2} together with the right-hand side of \eqref{eq221}, we have 
	\[
	\left\|M_{\alpha,\overrightarrow{S_{I,n}}}\right\|_{\ell^p\to \ell^q}= (1+(n-1)2^{\alpha q-q})^{1/q}.
	\]

	For the necessity, suppose that $\|M_{\alpha,\vec{G}}\|_{\ell^p\to \ell^q}=(1+(n-1)2^{\alpha q-q})^{1/q}$. By Lemma \ref{lem3-2}, we may assume, without loss of generality, that
	\[
	\sum_{j=1}^{n}(M_{\alpha,\vec{G}}\delta_1(j))^q=\max_{k\in V_{\vec{G}}}\sum_{j=1}^{n}(M_{\alpha,\vec{G}}\delta_k(j))^q.
	\]
	
	Noting that $M_{\alpha,\vec{G}}\delta_1(1)=1$ and $M_{\alpha,\vec{G}}\delta_1(j)\leq 2^{\alpha-1}$ for all $j\in\{2,\ldots,n\}$. By hypothesis, it follows that for every $j\in\{2,\ldots,n\}$, we have
	\[
	M_{\alpha,\vec{G}}\delta_1(j)= 2^{\alpha-1},
	\]
	which means that $N_{\vec{G}}^{+}(j)=\{1\}$, then $\vec{G}\sim\overrightarrow{S_{I,n}}$.
\end{proof}

\begin{thm}
Let $n\geq 2$, $0\leq \alpha<1$, $\overrightarrow{S_{I,n}}=(V_{\overrightarrow{S_{I,n}}},E_{\overrightarrow{S_{I,n}}})$, $V_{\overrightarrow{S_{I,n}}}=\{1,\ldots,n\}$, $E_{\overrightarrow{S_{I,n}}}=\{(i,1):i=2,\ldots,n\}$.

{\rm(i)} If $0<p\leq q\leq 1$, then
\[
\big\|M_{\alpha,\overrightarrow{S_{I,n}}}\big\|_{\ell^p\to \ell^q}=(1+(n-1)2^{\alpha q-q})^{1/q}.
\]

{\rm(ii)} If $0<p\leq 1< q<\infty$, then
\[
\big\|M_{\alpha,\overrightarrow{S_{I,n}}}\big\|_{\ell^p\to \ell^q}=(1+(n-1)2^{\alpha q-q})^{1/q}.
\]

{\rm(iii)} If $1<p\leq q<\infty$, then
\[
(1+(n-1)2^{\alpha q-q})^{1/q}\leq \big\|M_{\alpha,\overrightarrow{S_{I,n}}}\big\|_{\ell^p\to \ell^q}\leq
(1+(n-1)2^{\alpha q-q/p})^{1/q}.
\]

{\rm(iv)} If $0<p<\infty$, $q=\infty$, then
\[
\big\|M_{\alpha,\overrightarrow{S_{I,n}}}\big\|_{\ell^p\to \ell^{\infty}}=\begin{cases}
1	&  p\leq 1/\alpha,\\
2^{\alpha-1/p}	& 1/\alpha<p<\infty.
\end{cases}
\]

{\rm(v)} If $p=\infty$, $q=\infty$, then
\[
\big\|M_{\alpha,\overrightarrow{S_{I,n}}}\big\|_{\ell^{\infty}\to \ell^{\infty}}=2^\alpha.
\]
\end{thm}
\begin{proof}
Without loss of generality, we assume that $\|f\|_p=1$ in what follows.

{\rm(i)} It was proved in Theorem \ref{thm3-3} (ii).

{\rm(ii)(iii)} For $0<p\leq q<\infty$ and $1<q<\infty$, we have
\[
M_{\alpha,\overrightarrow{S_{I,n}}}f(i)=\begin{cases}
|f(1)|	&  i=1,\\
\max\{|f(i)|,2^{\alpha-1}(|f(1)|+|f(i)|)\}	& i=2,\ldots,n.
\end{cases}
\]
	
For $a,b>0$, the inequalities
\begin{align}\label{pineq}
(a+b)^p\le 2^{p-1}(a^p+b^p) \quad (p>1), \qquad (a+b)^p\le a^p+b^p \quad (0<p\le1)
\end{align}
hold. Then we have
\begin{align}\label{eq2663}
2^{\alpha-1}(|f(1)|+|f(i)|)\leq \begin{cases}
	2^{\alpha-1}	& 0<p\leq 1,\\
	2^{\alpha-1/p}	& 1<p<\infty.
	\end{cases}
\end{align}  

Set
	$$V_1:=\{i\in \{2,\ldots,n\} : 2^{\alpha-1}(|f(1)|+|f(i)|)\leq |f(1)|\},$$ $$V_2:=\{i\in \{2,\ldots,n\} : 2^{\alpha-1}(|f(1)|+|f(i)|)> |f(1)|\}.$$
Note that for $0<p\leq q<\infty$, it holds that
\[\Big(\sum_{j=1}^{n}|f(j)|^q\Big)^{p/q}\leq \sum_{j=1}^{n}|f(j)|^p=1.
\]
Then for $0<p\leq 1$, by \eqref{eq2663}, we have
	\begin{align*}
	\Big\|M_{\alpha,\overrightarrow{S_{I,n}}}f\Big\|_{q}^q&=|f(1)|^q+\sum_{i\in V_1}|f(i)|^q+\sum_{i\in V_2}(2^{\alpha-1}(|f(i)|+|f(1)|))^q\\
	&\leq |f(1)|^q+\sum_{i\in V_1}|f(i)|^q+2^{\alpha q-q}|V_2|\\
	&\leq 1+2^{\alpha q-q}|V_2|\\
	&\leq 1+(n-1)2^{\alpha q-q}.
	\end{align*}
	
Since $\|\delta_1\|_p=1$ and \eqref{eq2664}, it follows that for any $0<p,q<\infty$, we have
\begin{align}\label{eq2665}
\|M_{\alpha,\overrightarrow{S_{I,n}}}\|_{\ell^p\to\ell^q}
\ge \frac{\|M_{\alpha,\overrightarrow{S_{I,n}}}\delta_1\|_q}{\|\delta_1\|_p}
= 1+(n-1)2^{\alpha q-q}.
\end{align}
This verifies (ii).

For $1<p<\infty$, by \eqref{eq2663}, we have
\begin{align*}
	\left\|M_{\alpha,\overrightarrow{S_{I,n}}}f\right\|_{q}^q&=|f(1)|^q+\sum_{i\in V_1}|f(i)|^q+\sum_{i\in V_2}(2^{\alpha-1}(|f(i)|+|f(1)|))^q\\
	&\leq |f(1)|^q+\sum_{i\in V_1}|f(i)|^q+2^{\alpha q-q/p}|V_2|\\
	&\leq 1+2^{\alpha q-q/p}|V_2|\\
	&\leq 1+(n-1)2^{\alpha q-q/p}.
\end{align*}
The lower bound follows from \eqref{eq2665}, and hence hence (iii) follows.

{\rm(iv)} For $0<p<\infty$ and $q=\infty$, we have $|f(i)|\le 1$ and
\[
2^{\alpha-1}(|f(1)|+|f(i)|)\le \max\{2^{\alpha-1},2^{\alpha-1/p}\}.
\]
Therefore,
	\[
	\big\|M_{\alpha,\overrightarrow{S_{I,n}}}f\big\|_{\infty}\leq \max\{1,2^{\alpha-1/p}\}.
	\]

To estimate the lower bound, we choose  $f=\delta_1$, then  $M_{\alpha,\overrightarrow{S_{I,n}}}\delta_1(1)=1$, and
$M_{\alpha,\overrightarrow{S_{I,n}}}\delta_1(i)=2^{\alpha-1}$ for $ i\in\{2,3,\ldots,n\}$, which implies that
\begin{align}\label{eq2666}
\big\| M_{\alpha,\overrightarrow{S_{I,n}}}\big\|_{\ell^p\to \ell^{\infty}}\geq \frac{\big\| M_{\alpha,\overrightarrow{S_{I,n}}}\delta_1\big\|_{\infty}}{\Vert \delta_1 \Vert_{p}}=1.
\end{align}
	
If we choose another test function
\[
f(i)=\begin{cases}
	2^{-1/p}	& i=1,2,\\
	0	 & i=3,4,\ldots,n.
	\end{cases}
\] 
A direct calculation yields
\[
\|f\|_p=1,\qquad M_{\alpha,\overrightarrow{S_{I,n}}}f(1)=2^{-1/p},
\]
and
\[
M_{\alpha,\overrightarrow{S_{I,n}}}f(2)=\max\{f(2),2^{\alpha-1}(f(1)+f(2))\}=2^{\alpha-1/p},
\]
while for $i\in\{3,4,\ldots,n\}$,
\[
M_{\alpha,\overrightarrow{S_{I,n}}}f(i)=\max\{f(i),2^{\alpha-1}(f(i)+f(2))\}=2^{\alpha-1-1/p}.
\]
Thus we have
\begin{align}\label{eq2667}
	\big\| M_{\alpha,\overrightarrow{S_{I,n}}}\big\|_{\ell^p\to \ell^{\infty}}\geq \frac{\big\| M_{\alpha,\overrightarrow{S_{I,n}}}f\big\|_{\infty}}{\Vert f \Vert_{p}}=2^{\alpha-1/p}.
\end{align}

Using \eqref{eq2666} and \eqref{eq2667}, we get
\[
\big\|M_{\alpha,\overrightarrow{S_{I,n}}}\big\|_{\ell^p\to \ell^\infty}\ge \max\{1,2^{\alpha-1/p}\},
\]
which is exactly (iv).

{\rm(v)} For $p=q=\infty$, we have
    \[
    \big\|M_{\alpha,\overrightarrow{S_{I,n}}}f\big\|_{\infty}\leq \max\{1,2^{\alpha}\}=2^\alpha.
    \]

For the lower bound, we take 
\[f(i)=\begin{cases}
    	1	& i=1,2,\\
    	0	& i=3,4,\ldots,n.
    \end{cases}
\]
A straightforward computation shows that
\[ \Vert f\Vert_{\infty}=1,\qquad  M_{\alpha,\overrightarrow{S_{I,n}}}f(1)=1,\qquad M_{\alpha,\overrightarrow{S_{I,n}}}f(2)= 2^{\alpha},\]
and for $i=3,4,\ldots,n$,
\[M_{\alpha,\overrightarrow{S_{I,n}}}f(i)= 2^{\alpha-1}.\]
Hence we obtain that
\[
\big\|M_{\alpha,\overrightarrow{S_{I,n}}}f\big\|_{\ell^p\to \ell^{\infty}}\geq \max\{1,2^{\alpha},2^{\alpha-1}\}=2^\alpha,
\]
which proves (v).
\end{proof}

\begin{thm}
Let $n\geq 2$, $0\leq \alpha<1$, $\overrightarrow{S_{O,n}}=(V_{\overrightarrow{S_{O,n}}},E_{\overrightarrow{S_{O,n}}})$, $V_{\overrightarrow{S_{O,n}}}=\{1,\ldots,n\}$, $E_{\overrightarrow{S_{O,n}}}=\{(1,i):i=2,\ldots,n\}$.
	
{\rm(i)} If $0<p\leq q\leq 1$, then
\[
\big\|M_{\alpha,\overrightarrow{S_{O,n}}}\big\|_{\ell^p\to \ell^q}=(1+n^{\alpha q-q})^{1/q}.
\]
	
{\rm(ii)} If $0<p\leq1< q<\infty$,  then
\[
\big\|M_{\alpha,\overrightarrow{S_{O,n}}}\big\|_{\ell^p\to \ell^q}=	(1+n^{\alpha q-q})^{1/q}.
\]
	
{\rm(iii)} If $1<p\leq q<\infty$, then
\[
(1+n^{\alpha q-q})^{1/q}\leq \big\|M_{\alpha,\overrightarrow{S_{O,n}}}\big\|_{\ell^p\to \ell^q}\leq
(1+n^{\alpha q-q/p})^{1/q}.
\]
	
{\rm(iv)} If $0<p<\infty$ and $q=\infty$, then
\[
\big\|M_{\alpha,\overrightarrow{S_{O,n}}}\big\|_{\ell^p\to \ell^{\infty}}=\begin{cases}
1	&  p\leq 1/\alpha,\\
n^{\alpha-1/p}	&  1/\alpha<p<\infty.
\end{cases}
\]
	
{\rm(v)} If $p=\infty$ and $q=\infty$, then
\[
\big\|M_{\alpha,\overrightarrow{S_{O,n}}}\big\|_{\ell^{\infty}\to \ell^{\infty}}=n^\alpha.
\]
\end{thm}
\begin{proof}

Without loss of generality, take $\|f\|_p=1$ in what follows.

\rm(i) This follows from Theorem \ref{thm3-3} (i).
	
{\rm(ii)(iii)} For $0<p\leq q<\infty$ and $1<q<\infty$, we have
\[
M_{\alpha,\overrightarrow{S_{O,n}}}f(i)=\begin{cases}
\displaystyle	\max\Big\{|f(1)|, n^{\alpha-1}\sum_{j=1}^{n}|f(j)|\Big\}	&  i=1,\\
|f(i)|	& i=2,\ldots,n.
\end{cases}
\]
It follows from \eqref{pineq} that
$$
n^{\alpha-1}\sum_{j=1}^{n}|f(j)|\leq 
\begin{cases}
n^{\alpha-1}	& 0<p\leq 1,\\
n^{\alpha-1/p}	& 1<p<\infty.
\end{cases}
$$
We proceed by considering two cases.

\textbf{Case 1.} Assume $|f(1)|\geq n^{\alpha-1}\sum_{j=1}^{n}|f(j)|$.
Then for $0<p\leq q<\infty$, we have
\begin{align*}
\big\|M_{\alpha,\overrightarrow{S_{O,n}}}f\big\|_{q}^q=\sum_{j=1}^n|f(j)|^q
\leq \Big(\sum_{j=1}^n|f(j)|^p\Big)^{q/p}=1.
\end{align*}

\textbf{Case 2.} Assume $|f(1)|<n^{\alpha-1}\sum_{j=1}^{n}|f(j)|$.
Then for $0<p\leq 1$, we have
\begin{align*}
\big\|M_{\alpha,\overrightarrow{S_{O,n}}}f\big\|_{q}^q\leq \sum_{j=2}^n|f(j)|^q+n^{\alpha q-q}\leq 1+n^{\alpha q-q}.
\end{align*}
And for $1<p<\infty$, we have
\begin{align*}
\big\|M_{\alpha,\overrightarrow{S_{O,n}}}f\big\|_{q}^q\leq \sum_{j=2}^n|f(j)|^q+n^{\alpha q-q/p}\leq 1+n^{\alpha q-q/p}.
\end{align*}
	
These two cases, together with \eqref{eq26821}, yield (ii) and (iii).

{\rm(iv)} For $0<p<\infty$ and $q=\infty$, the arguments in (ii) and (iii) imply that
	\[
	\big\|M_{\alpha,\overrightarrow{S_{O,n}}}f\big\|_{\infty}\leq \max\{1,n^{\alpha-1/p}\}.
	\]
	
To establish a lower bound, we choose two test functions. Taking $f=\delta_1$, we have
\[
M_{\alpha,\overrightarrow{S_{O,n}}}\delta_1(1)=1\quad \text{and}\quad M_{\alpha,\overrightarrow{S_{O,n}}}\delta_1(i)=0 \quad  \text{for}\quad i=2,3,\ldots,n.
\]
Taking $f(i)=n^{-1/p}$ for every $i\in\{1,2,\ldots,n\}$, we have
\[
M_{\alpha,\overrightarrow{S_{O,n}}}f(1)=\max\{n^{-1/p},n^{\alpha-1/p}\}=n^{\alpha-1/p}
\]
and for $i=2,3,\ldots,n$,
\[M_{\alpha,\overrightarrow{S_{O,n}}}f(i)=n^{-1/p}.\]
This gives
\[
\big\|M_{\alpha,\overrightarrow{S_{O,n}}}f\big\|_{\infty}\geq \max\{1,n^{\alpha-1/p}\},
\]
which establishes (iv).

{\rm(v)} For $p=q=\infty$, it is clear that
	\[
	\big\|M_{\alpha,\overrightarrow{S_{O,n}}}f\big\|_{\infty}\leq \max\{1,n^{\alpha}\}=n^\alpha.
	\]

To show sharpness of the constant $n^\alpha$, we take $f(i)=1$ for each $i\in\{1,\dots,n\}$, which yields
\[
\big\|M_{\alpha,\overrightarrow{S_{O,n}}}f\big\|_{\infty}\geq \max\{1,n^{\alpha}\}=n^\alpha.
\]

This completes the proof of the theorem.
\end{proof}

We have previously established the sharp constants for the fractional Hardy-Littlewood maximal operator on the inward and outward star graphs from $\ell^p$ to $\ell^q$ for all cases except $1<p\le q<\infty$. To complete the picture for this remaining range, we turn to the $\ell^p\to\ell^p$ setting. To this end, we first present a general lemma on the attainability of the operator norm for arbitrary finite weakly connected digraphs. We then focus on the inward and outward star graphs, $\overrightarrow{S_{I,n}}$ and $\overrightarrow{S_{O,n}}$, and provide, respectively, the explicit extremal functions that attain the $\ell^p\to\ell^p$ norm for each graph.

\begin{lem}
Let $\vec{G}=(V_{\vec{G}},E_{\vec{G}})$ be a finite weakly connected directed graph. For $0\le \alpha<1$ and $0<p<\infty$, there exists $f:V_{\vec{G}}\to \mathbb{R}^+$ such that
\[
\big\|M_{\alpha,\vec{G}}\big\|_{\ell^p\to \ell^p}=\frac{\big\|M_{\alpha,\vec{G}}f\big\|_{p}}{\|f\|_p}.
\]
\end{lem}
The proof of the lemma is similar to the argument in Lemma 3.1 of \cite{XZ2025}. We omit the details.

\begin{thm}\label{thm3.4}
Let $n\ge 2$, $0\le \alpha<1$, and $1\leq p<\infty$. Let $\overrightarrow{S_{I,n}}$ denote the inward star graph on vertices $\{1,\dots,n\}$ with edges  $\{(i,1):i=2,\ldots,n\}$. Then there exists $f:V_{\overrightarrow{S_{I,n}}}\to \mathbb{R}^+$ such that
\begin{align}\label{eqn26823}
\big\|M_{\alpha,\overrightarrow{S_{I,n}}}\big\|_{\ell^p\to \ell^p}
= \frac{\big\|M_{\alpha,\overrightarrow{S_{I,n}}}f\big\|_p}{\|f\|_p},
\end{align}
with $f(1)=\max_{1\leq j\leq n}f(j)$ and $f$ taking at most two values.
\end{thm}

\begin{proof}
Assume that $f$ satisfies \eqref{eqn26823}. Without loss of generality, let $k\in\{1,\dots,n\}$ be such that
\[
f(2)\ge \cdots \ge f(k)\ge f(1)\ge f(k+1)\ge \cdots \ge f(n)\geq 0,
\] and $f\not\equiv 0$.
Take
\[
F(j)=\begin{cases}
f(2)	& j=1,\\
f(1)	& j=2,\\
f(j)	& 3\leq j\leq n.
\end{cases}
\]
Then we have $\Vert F\Vert_{p}=\Vert f\Vert_{p}$ and $F(1)\geq F(j)$ for all $j\in \{2,3,\ldots,n\}$.

A straightforward computation gives
\[
M_{\alpha,\overrightarrow{S_{I,n}}}F(1)=F(1)=f(2),\qquad
M_{\alpha,\overrightarrow{S_{I,n}}}f(1)=f(1),
\]
and for $i=3,\dots,n$,
\begin{align*}
	M_{\alpha,\overrightarrow{S_{I,n}}}F(i) &= \max\{f(i),\,2^{\alpha-1}(f(i)+f(2))\},\\
	M_{\alpha,\overrightarrow{S_{I,n}}}f(i) &= \max\{f(i),\,2^{\alpha-1}(f(i)+f(1))\}.
\end{align*}
It follows that for $i=1,3,\dots,n$,
\[
M_{\alpha,\overrightarrow{S_{I,n}}}F(i) \ge M_{\alpha,\overrightarrow{S_{I,n}}}f(i).
\]

For $i=2$, we have
\begin{align*}
	M_{\alpha,\overrightarrow{S_{I,n}}}f(2) &= \max\{f(2),\,2^{\alpha-1}(f(2)+f(1))\}
\end{align*}	
and
\begin{align*}	
	M_{\alpha,\overrightarrow{S_{I,n}}}F(2) &= \max\{f(1),\,2^{\alpha-1}(f(1)+f(2))\}
	= 2^{\alpha-1}(f(1)+f(2)).
\end{align*}

We now distinguish two cases.

\textbf{Case 1.} If $f(2)\leq 2^{\alpha-1}(f(2)+f(1))$, then
\[
M_{\alpha,\overrightarrow{S_{I,n}}}f(2)=M_{\alpha,\overrightarrow{S_{I,n}}}F(2).
\]

\textbf{Case 2.} If $f(2)> 2^{\alpha-1}(f(2)+f(1))$, then
\[
M_{\alpha,\overrightarrow{S_{I,n}}}f(2)=f(2),
\]
hence
\begin{align*}
&\sum_{i=1}^{2}(M_{\alpha,\overrightarrow{S_{I,n}}}F(i))^p-\sum_{i=1}^{2}(M_{\alpha,\overrightarrow{S_{I,n}}}f(i))^p\\
&=\big(f(2)^p+2^{\alpha p-p}(f(2)+f(1))^p\big)-\big(f(1)^p+f(2)^p\big)\\
&\geq (2^{\alpha p}-1)f(1)^p\\
&\geq 0.
\end{align*}

Therefore for  $0<p<\infty$, we have
\[
\big\|M_{\alpha,\overrightarrow{S_{I,n}}}F\big\|_p\geq \big\|M_{\alpha,\overrightarrow{S_{I,n}}}f\big\|_p,
\]
from which it follows that
\begin{align}\label{eqn268232}
\big\|M_{\alpha,\overrightarrow{S_{I,n}}}\big\|_{\ell^p\to \ell^p}\geq  \frac{\big\|M_{\alpha,\overrightarrow{S_{I,n}}}F\big\|_p}{\|F\|_p}\geq
\frac{\big\|M_{\alpha,\overrightarrow{S_{I,n}}}f\big\|_p}{\|f\|_p}=\big\|M_{\alpha,\overrightarrow{S_{I,n}}}\big\|_{\ell^p\to \ell^p}.
\end{align}
This shows that $F$ is also an extremizer.

We may now suppose that $f$ is non-increasing on $V_{\overrightarrow{S_{I,n}}}$, i.e.,
\begin{align*}
f(1)\ge f(2)\ge \cdots \ge f(n)\geq 0,
\end{align*}
and $f\not\equiv 0$. 
Then we have
\begin{align}\label{eq268233}
M_{\alpha,\overrightarrow{S_{I,n}}}f(i)=\begin{cases}
f(1)	& i=1,\\
2^{\alpha-1}(f(i)+f(1))	&i=2,\ldots,n.
\end{cases}
\end{align}

By taking the function
\[
\tilde{f}(i)=\begin{cases}
	f(1)	& i=1,\\[2mm]
	\left(\frac{\sum_{i=2}^{n}f(i)^p}{n-1}\right)^{1/p}	&i=2,\ldots,n,
\end{cases}
\]
we have $\Vert \tilde{f}\Vert_{p}=\Vert f\Vert_{p}$ and also
\[
M_{\alpha,\overrightarrow{S_{I,n}}}\tilde{f}(i)=\begin{cases}
f(1)	& i=1,\\
2^{\alpha-1}\left(\left(\frac{\sum_{i=2}^{n}f(i)^p}{n-1}\right)^{1/p}+f(1)\right)&i=2,\ldots,n.
\end{cases}
\]

By Minkowski's inequality, for $1\le p<\infty$, we have
\begin{align*}
\sum_{i=2}^{n}(M_{\alpha,\overrightarrow{S_{I,n}}}\tilde{f}(i))^p&=(n-1)2^{\alpha p-p}\Big(\Big(\frac{\sum_{i=2}^{n}f(i)^p}{n-1}\Big)^{1/p}+f(1)\Big)^{p}\\
&=2^{\alpha p-p}\Big(\Big(\sum_{i=2}^{n}f(i)^p\Big)^{1/p}+\Big(\sum_{i=2}^{n}f(1)^p\Big)^{1/p}\Big)^p\\
&\geq 2^{\alpha p-p}\sum_{i=2}^{n}(f(i)+f(1))^p\\
&=\sum_{i=2}^{n}(M_{\alpha,\overrightarrow{S_{I,n}}}f(i))^p.
\end{align*}
By the same argument as in \eqref{eqn268232}, we have that $\tilde{f}$ is also an extremizer, which yields the desired result. 
\end{proof}

In the particular case $p=2$, the $\ell^p\to\ell^p$ norm of $M_{\alpha,\overrightarrow{S_{I,n}}}$ can be computed explicitly.

\begin{thm}
For $n\ge 3$ and $0\le \alpha<1$, let $\overrightarrow{S_{I,n}}$ denote the inward star graph on vertices $\{1,\dots,n\}$ with edges $\{(i,1):i=2,\ldots,n\}$.   Then
\[
\left\|M_{\alpha,\overrightarrow{S_{I,n}}}\right\|_{\ell^2\to \ell^2}=\left(\frac{1}{2}+\frac{n+\sqrt{4n-4+(n+2^{2-2\alpha}-2)^2}}{2^{3-2\alpha}}\right).
\]
\end{thm}

\begin{proof}  Let $f:V_{\overrightarrow{S_{I,n}}}\to \mathbb{R}^+$ be non-increasing on its vertex set. Then by \eqref{eq268233}, we have
\begin{align*} 
&\big\|M_{\alpha,\overrightarrow{S_{I,n}}}f\big\|_{2}^2=f(1)^2+\sum_{i=2}^{n}(2^{\alpha-1}(f(i)+f(1)))^2\\
&=(1+2^{2\alpha-2}(n-1))f(1)^2+2^{2\alpha-2}\sum_{i=2}^{n}f(i)^2+2^{2\alpha-2}\sum_{i=2}^{n}2f(i)f(1)\\
&\leq (1+2^{2\alpha-2}(n-1)+(n-1)2^{2\alpha-2}x)f(1)^2+(2^{2\alpha-2}+2^{2\alpha-2}x^{-1})\sum_{i=2}^{n}f(i)^2,
\end{align*}
where the last inequality follows from $2ab\le xa^2+x^{-1}b^2$ for $a,b\ge0$, $x>0$, with $x$ to be fixed later.

Let
\[
1+2^{2\alpha-2}(n-1)+(n-1)2^{2\alpha-2}x
=2^{2\alpha-2}+2^{2\alpha-2}x^{-1}.
\]
Solving for $x>0$, we obtain the positive root
\[
x=\frac{2-2^{2-2\alpha}-n+\sqrt{4(n-1)+(n-2+2^{2-2\alpha})^2}}{2(n-1)}.
\]
Thus we have
\begin{align*}
\big\|M_{\alpha,\overrightarrow{S_{I,n}}}\big\|_{\ell^2\to \ell^2}^2&\leq1+2^{2\alpha-2}(n-1)+(n-1)2^{2\alpha-2}x \\
&=\frac{1}{2}+\frac{n+\sqrt{4n-4+(n+2^{2-2\alpha}-2)^2}}{2^{3-2\alpha}}\\
&=:C_{n,\alpha}^2.
\end{align*}

Now we show that $C_{n,\alpha}$ is sharp. By Theorem \ref{thm3.4}, we may choose a function $f:V_{S_{I,n}}\to \mathbb{R}^+$  satisfying $f(2)=\cdots=f(n)=1$ and $f(1)=t\geq 1$, where the value of $t$ will be fixed later. Consequently, we obtain
\[
\frac{\big\|M_{\alpha,\overrightarrow{S_{I,n}}}f\big\|_{2}^2}{\|f\|_{2}^2}=\frac{t^2+(n-1)(2^{\alpha-1}(1+t))^{2}}{n-1+t^2}.
\]
Letting
\[
\frac{t^2+(n-1)(2^{\alpha-1}(1+t))^{2}}{n-1+t^2}=C_{n,\alpha}^2,
\]
we have
\[
t=\frac{1}{2}(\sqrt{4n-4+(n-2^{2-2\alpha}-2)^2}+n+2^{2-2\alpha}-2).
\]
Clearly $t\ge 1$, and the proof is complete.
\end{proof}

\begin{thm}\label{thm3.6}
Let $n\ge 2$, $0\le \alpha<1$, and $0<p<\infty$. Let $\overrightarrow{S_{O,n}}$ denote the outward star graph on vertices $\{1,\dots,n\}$ with edges $\{(1,i):i=2,\ldots,n\}$. Then there exists $f:V_{\overrightarrow{S_{O,n}}}\to \mathbb{R}^+$ such that
\begin{align}\label{eqn268235}
\big\|M_{\alpha,\overrightarrow{S_{O,n}}}\big\|_{\ell^p\to \ell^p}
= \frac{\big\|M_{\alpha,\overrightarrow{S_{O,n}}}f\big\|_p}{\|f\|_p},
\end{align}
with $f(1)=\min_{1\leq j\leq n}f(j)$ and $f$ taking at most two values.
\end{thm}

\begin{proof}
Assume $f$ satisfies \eqref{eqn268235}. Then, without loss of generality, there exists $k\in\{1,\dots,n\}$ such that the inequalities
\[
0\le f(2)\le \cdots \le f(k-1)\le f(1)\le f(k)\le \cdots \le f(n)
\]
hold, and $f\not\equiv 0$. Take
\[
F(j)=\begin{cases}
	f(2)	& j=1,\\
	f(1)	& j=2,\\
	f(j)	& 3\leq j\leq n.
\end{cases}
\]
Then $\Vert F\Vert_{p}=\Vert f\Vert_{p}$ and $F(1)\leq F(j)$ for all $j\in \{2,3,\ldots,n\}$.

A direct calculation then gives
\[
M_{\alpha,\overrightarrow{S_{O,n}}}f(i)=\begin{cases}
\displaystyle \max\Big\{f(1),n^{\alpha-1}\sum_{j=1}^{n}f(j)\Big\}	& i=1,\\
f(i)	& i=2,\ldots,n,
\end{cases}
\]
and 
\[	M_{\alpha,\overrightarrow{S_{O,n}}}F(1)=\max\Big\{f(2),n^{\alpha-1}\sum_{j=1}^{n}f(j)\Big\}= n^{\alpha-1}\sum_{j=1}^{n}f(j),\]
\begin{align*}
M_{\alpha,\overrightarrow{S_{O,n}}}F(i)&=\begin{cases}
f(1)    & i=2,\\
f(i)	& i=3,\ldots,n.
\end{cases}
\end{align*}

We proceed by considering two cases.

\textbf{Case 1.} If $f(1)\le n^{\alpha-1}\sum_{j=1}^{n}f(j)$, then
\[
M_{\alpha,\overrightarrow{S_{O,n}}}F(i)\ge M_{\alpha,\overrightarrow{S_{O,n}}}f(i)
\]
for every $i=1,\dots,n$.

\textbf{Case 2.} If $f(1)> n^{\alpha-1}\sum_{j=1}^{n}f(j)$, then
\[M_{\alpha,\overrightarrow{S_{O,n}}}f(1)=f(1),\]
hence
\begin{align*}
&\sum_{i=1}^{2}(M_{\alpha,\overrightarrow{S_{O,n}}}F(i))^p-\sum_{i=1}^{2}(M_{\alpha,\overrightarrow{S_{O,n}}}f(i))^p\\
&=\Big(n^{\alpha-1}\sum_{j=1}^{n}f(j)\Big)^p-f(2)^p\\
&\geq (n^{\alpha p}-1)f(2)^p\\
&\geq 0.
\end{align*}

Consequently, for $0<p<\infty$,
\[
\big\|M_{\alpha,\overrightarrow{S_{O,n}}}F\big\|_p \ge \big\|M_{\alpha,\overrightarrow{S_{O,n}}}f\big\|_p,
\]
thereby establishing $F$ as an extremizer as well.

Assume $0<f(1)\le \cdots \le f(n)$ with $f\not\equiv 0$, and choose $\tilde{f}$ such that
\[
\tilde{f}(i)=\begin{cases}
	f(1)	& i=1,\\[1mm]
	\left(\frac{\sum_{i=2}^{n}f(i)^p}{n-1}\right)^{1/p}	&i=2,\ldots,n.
\end{cases}
\]
Then we have $\Vert \tilde{f}\Vert_{p}=\Vert f\Vert_{p}$,
\begin{align}\label{eqn268237}
M_{\alpha,\overrightarrow{S_{O,n}}}f(i)
=\begin{cases}
n^{\alpha-1}\sum_{j=1}^n f(j) & i=1, \\
f(i)	& i=2,\ldots,n,
\end{cases}
\end{align}
and
\[
M_{\alpha,\overrightarrow{S_{O,n}}}\tilde{f}(i)=\begin{cases}
n^{\alpha-1}\sum_{j=1}^n \tilde{f}(j) & i=1, \\[1mm]
\tilde{f}(i)	& i=2,\ldots,n.
\end{cases}
\]

Observe that 
\begin{align*}
\sum_{j=2}^{n}(M_{\alpha,\overrightarrow{S_{O,n}}}\tilde{f}(j))^p=\sum_{j=2}^{n}(M_{\alpha,\overrightarrow{S_{O,n}}}f(i))^p.
\end{align*}
By H\"{o}lder's inequality, we have
\[
\sum_{j=2}^{n}f(j)\leq (n-1)^{1-1/p}\big(\sum_{j=2}^{n}f(j)^p\big)^{1/p},
\]
and then
\begin{align*}
M_{\alpha,\overrightarrow{S_{O,n}}}\tilde{f}(1)-M_{\alpha,\overrightarrow{S_{O,n}}}f(1)&=n^{\alpha-1}\Big((n-1)\Big(\frac{\sum_{j=2}^{n}f(j)^p}{n-1}\Big)^{1/p}-\sum_{j=2}^{n}f(j)\Big)\geq 0.
\end{align*}
We deduce from this that
\[
\big\|M_{\alpha,\overrightarrow{S_{O,n}}}\tilde{f}\big\|_p \ge \big\|M_{\alpha,\overrightarrow{S_{O,n}}}f\big\|_p,
\]
and therefore the proof of the theorem is complete.
\end{proof}

\begin{thm}
If $n\geq 3$, $0\leq \alpha<1$, then
\[
\big\|M_{\alpha,\overrightarrow{S_{O,n}}}\big\|_{\ell^2\to \ell^2}=\bigg(\frac{n^{2\alpha-1}+\sqrt{(n^{2\alpha+1}+1)^2-4n^{2\alpha-2}}}{2}\bigg)^{1/2}.
\]
\end{thm}

\begin{proof}
By Theorem \ref{thm3.6}, we may assume that $f:V_{\overrightarrow{S_{O,n}}}\to\mathbb{R}^+$ is an extremal function satisfying
\[
0\leq a=f(1)\le f(2)=\cdots=f(n)=b,\qquad \|f\|_2=1.
\] 
Then by \eqref{eqn268237}, we have
\begin{align*}
&\big\|M_{\alpha,\overrightarrow{S_{O,n}}}f\big\|_2^2=(n^{\alpha-1}\sum_{j=1}^n f(j))^2+\sum_{i=2}^{n}f(i)^2\\
&=n^{2\alpha-2}+2(n-1)n^{2\alpha-2}ab+n^{2\alpha-2}(n-1)(n-2)b^2+(n-1)b^2\\
&\leq n^{2\alpha-2}+(n-1)n^{2\alpha-2}(xa^2+(x^{-1}b^2))+n^{2\alpha-2}(n-2)+1)(n-1)b^2\\
&=n^{2\alpha-2}+(n^{2\alpha-2}(n-1)x)a^2+(n^{2\alpha-2}x^{-1}+n^{2\alpha-2}(n-2)+1)(n-1)b^2,
\end{align*}
where the last inequality follows from $2cd\le xc^2+x^{-1}d^2$ for $c,d\geq 0$, $x>0$, with $x$ will be fixed later.

It follows from $n^{2\alpha-2}(n-1)x=n^{2\alpha-2}x^{-1}+n^{2\alpha-2}(n-2)+1$ that
\[
x=\frac{n^{2\alpha-2}(n-2)+1+\sqrt{(n^{2\alpha-1}+1)^2-4n^{2\alpha-2}}}{2n^{2\alpha-2}(n-1)}.
\]
This gives that
\begin{align*}
\big\|M_{\alpha,\overrightarrow{S_{O,n}}}\big\|_2^2&\leq n^{2\alpha-2}+n^{2\alpha-2}(n-1)x\\ &=\frac{n^{2\alpha-1}+1+\sqrt{(n^{2\alpha-1}+1)^2-4n^{2\alpha-2}}}{2}\\
&=:\widetilde{C_{n,p}}^2.
\end{align*}

Now we establish that $\widetilde{C_{n,p}}$ is sharp. Applying Theorem~\ref{thm3.6}, we take $h:V_{S_{O,n}}\to \mathbb{R}^+$ satisfying
\[
h(i)=
\begin{cases}
	y, & i=1,\\
	1, & i=2,\dots,n,
\end{cases}
\qquad (0\le y\le 1),
\]
where $y$ will be chosen later. By direct calculation, we have
\[
\big\|M_{\alpha,\overrightarrow{S_{O,n}}}\big\|_2^2\geq \frac{\big\|M_{\alpha,\overrightarrow{S_{O,n}}}h\big\|_2^2}{\|h\|_2^2}=\frac{n-1+n^{2\alpha-2}(y+n-1)^2}{n-1+y^2}.
\]
Let
\[
\frac{n-1+n^{2\alpha-2}(y+n-1)^2}{n-1+y^2}=\widetilde{C_{n,p}}^2.
\]
Solving for $y$ yields
\[
y=\frac{\sqrt{(n^{2-2\alpha}+n)^2-4n^{2-2\alpha}}-n+2-n^{2-2\alpha}}{2}.
\]
It follows immediately that $y<1$. This completes the proof.
\end{proof}

\end{document}